\documentclass[11pt,a4paper]{article}
\usepackage[utf8]{inputenc}
\usepackage[english]{babel}
\usepackage[a4paper,margin=25mm]{geometry}
\usepackage{amsmath,amssymb,amsfonts,amsthm}
\usepackage{xcolor}
\usepackage[numbers,sort&compress]{natbib}
\usepackage[unicode,hidelinks]{hyperref}
\usepackage{etoolbox}
\theoremstyle{plain}
\newtheorem{theorem}{Theorem}
\newtheorem*{lemma}{Lemma}
\theoremstyle{remark}
\newtheorem{remark}{Remark}
\newtheorem*{example}{Example}

\ifdefined\pdfmapfile
  \pdfmapfile{+cm.map}
  \pdfmapfile{+cmextra.map}
  \pdfmapfile{+latxfont.map}
  \pdfmapfile{+symbols.map}
\fi
\input{glyphtounicode}
\DeclareTextSymbolDefault{\textsection}{OMS}
\AtBeginDocument{\DeclareTextSymbolDefault{\textsection}{OMS}}
\hypersetup{pdftitle={The Fold Singularity in Transonic Gas Dynamics on the Type-Change Line of the Chaplygin Equation},pdfauthor={Azamat Mavletovich Shavlukov}}
\begin{document}
\title{The Fold Singularity in Transonic Gas Dynamics on the Type-Change Line of the Chaplygin Equation}
\author{Azamat Mavletovich Shavlukov}
\date{}
\maketitle
\begin{center}
\small
Institute of Mathematics with Computing Centre, Ufa Federal Research Centre of the Russian Academy of Sciences, 112 Chernyshevsky St., Ufa, 450008, Russia\par
E-mail: \href{mailto:aza3727@yandex.ru}{aza3727@yandex.ru}\par
ORCID: \href{https://orcid.org/0000-0003-1779-839X}{0000-0003-1779-839X}
\end{center}
\begin{abstract}
A nonlinear equation of mixed type, generalizing the steady transonic equation, is equivalent to a quasilinear system of two first-order equations. The hodograph transformation and the introduction of a potential reduce this system to the Chaplygin equation. We consider its analytic solutions in a sufficiently small open neighborhood of the origin. Suppose that the Jacobian of the hodograph transformation vanishes at $(0,0)$ on the type-change line of the Chaplygin equation and that $B_{vv}(0,0)\ne0$. Near the corresponding finite point of gradient catastrophe, the roots of the canonical fold catastrophe equation implicitly determine solutions of the quasilinear system. We equip the space of analytic solutions of the Chaplygin equation with the topology of uniform convergence of all derivatives on a fixed compact set. In this space, an open and dense set consists of solutions with the following property: every critical point of the hodograph transformation on the intersection of the compact set with the type-change line is a fold. In general, density does not persist in the Whitney topology on the entire open neighborhood. We also discuss normal forms of unstable singularities when the physical restrictions on the Chaplygin function are relaxed, as well as a possible physical interpretation of the result.
\end{abstract}
\noindent\textbf{Keywords:} Chaplygin equation, Tricomi equation, gradient catastrophe, singularity theory of differentiable mappings, fold
\par
\noindent\textbf{MSC2020:} 35M10, 58K05, 76H05.
\par

\section*{Introduction}

A fold singularity of solutions of the quasilinear system

\begin{equation}
	\begin{cases}
		uu_x+v_y=0,\\
		u_y=v_x,
	\end{cases}
	\label{tls}
\end{equation}
where $u=u(x,y)$ and $v=v(x,y)$, was described in \cite{shavfold}. This system is equivalent to the nonlinear steady transonic equation \cite[Eq.~(65)]{lin1948}
\begin{equation}
	w_x w_{xx}+w_{yy}=0,
	\label{te}
\end{equation}
where $w=w(x,y)$ is the normalized velocity potential in the $(x,y)$-plane.

Using the derivative formulas for the hodograph transformation, we reduce the quasilinear system \eqref{tls} to a linear system for the inverse functions $x=x(u,v)$ and $y=y(u,v)$. The introduction of a potential turns one equation of the linear system into an identity and reduces the other to the linear Tricomi equation of mixed type. At a finite point of gradient catastrophe, the Jacobian of the hodograph transformation vanishes. Near such a point, a finite sequence of analytic transformations expresses the solutions of system \eqref{tls} in terms of the roots of the canonical fold equation ($A_2$ in the $ADE$ classification \cite[\S 1]{arnold1972})
\begin{equation}
	R^2+S=0,
	\label{tsa2}
\end{equation}
where $R=R(u,v,x,y)$ and $S=S(x,y)$.

In the present paper, this result is generalized to the equation
\begin{equation}
K(w_x)w_{xx}+w_{yy}=0,
\label{nonlinear}
\end{equation}
which is reduced in the same way to the Chaplygin equation of mixed type:
\begin{equation}
	B_{uu}+K(u)B_{vv}=0.
	\label{chap}
\end{equation}
The coefficient $K(u)$ is called the Chaplygin function (see, e.g., \cite[\S 1]{ovsyannikov1960}). Its properties include the conditions (see, e.g., \cite[Chap.~1, \S\S\,2,3]{bers2016})
\begin{equation}
	K(0)=0, \quad K'(0) > 0.
	\label{Kcond}
\end{equation}
Conditions \eqref{Kcond} imply that, in a sufficiently small neighborhood of zero, $K(u)>0$ for $u>0$ and $K(u)<0$ for $u<0$. Hence equation \eqref{chap} is elliptic for $u>0$, hyperbolic for $u<0$, and changes type at $u=0$. Note that the normalization $K'(0)=1$ can be achieved \cite[Chap.~IV, \S 22]{ovsyannikovlectures}.

We have found no explicit statement concerning the smoothness class of the Chaplygin function in the physical literature (in particular, \cite{bers2016,ovsyannikovlectures,ry}). We assume that the Chaplygin function is analytic in a sufficiently small neighborhood of zero. The reasons for this assumption will be discussed in more detail below.

\section{Description of the fold singularity}
\label{secfold}

Let
\[
u=w_x,\qquad v=w_y.
\]
Then the nonlinear equation \eqref{nonlinear} is equivalent to the quasilinear system
\begin{equation}
\begin{cases}
K(u)u_x+v_y=0,\\
u_y=v_x.
\end{cases}
\label{system}
\end{equation}

Using the derivative relations for the hodograph transformation (see, e.g., \cite[Chap.~1, \S\,4]{ry}),
\begin{equation}
	\begin{gathered}
		u_x=Jy_v,\quad u_y=-Jx_v,\quad v_x=-Jy_u,\quad v_y=Jx_u,\\
		J=u_xv_y-u_yv_x,\qquad j=J^{-1}=x_uy_v-x_vy_u
	\end{gathered}
	\label{hodo}
\end{equation}
we reduce the quasilinear system \eqref{system} for the functions $u(x,y)$ and $v(x,y)$ to the linear system
\begin{equation}
	\begin{cases}
		x_u+K(u)y_v=0,\\
		x_v=y_u
	\end{cases}
	\label{lsystem}
\end{equation}
for the inverse functions $x(u,v)$ and $y(u,v)$, which implicitly determine solutions of system \eqref{system}.
Introducing the potential by
\begin{equation}
x=B_u,\qquad y=B_v
\label{potential}
\end{equation}
reduces the linear system \eqref{lsystem} to the Chaplygin equation \eqref{chap}.

The Jacobian \eqref{hodo} of the hodograph transformation then takes the form
\begin{equation}
j=-K(u)B_{vv}^2-B_{uv}^2.
\label{jacobian}
\end{equation}

Suppose that
\[
j(u_*,v_*)=0, \qquad u_*<\infty, \qquad v_*<\infty,
\]
\[
x_*=B_u(u_*,v_*)<\infty,\qquad y_*=B_v(u_*,v_*)<\infty, \qquad \Delta x=x-x_*, \qquad \Delta y=y-y_*.
\]

Consider the case in which the map \eqref{potential} has a differential of rank one at $(u_*, v_*)$. Then at least one of the values $y_v(u_*, v_*)$, $-x_v(u_*, v_*)$, $-y_u(u_*, v_*)$, $x_u(u_*, v_*)$ is nonzero.
At regular points, where $j(u,v)\ne0$, formulas \eqref{hodo} express the derivatives $u_x(x,y)$, $u_y(x,y)$, $v_x(x,y)$, $v_y(x,y)$ as the corresponding derivatives of $x(u,v)$ and $y(u,v)$ divided by $j(u,v)$. As $(u,v)$ approaches $(u_*,v_*)$ through regular points, the denominator tends to zero, while at least one numerator tends to a nonzero value. Consequently, the absolute value of at least one of the derivatives $u_x(x,y)$, $u_y(x,y)$, $v_x(x,y)$, $v_y(x,y)$ tends to infinity. At the same time, $(x,y)\to(x_*,y_*)$, and the functions $u(x,y)$ and $v(x,y)$ on the corresponding branch of the inverse mapping tend to the finite values $u_*,v_*$. This is precisely a gradient catastrophe. Here $(x_*,y_*)$ is a finite point of gradient catastrophe, where at least some of the first derivatives of the solution diverge, and $(u_*,v_*)$ is its image in the plane of hodograph variables. Thus, a gradient catastrophe of solutions of system \eqref{system} occurs at a point where the mapping $(u,v)\mapsto(x,y)$ has no smooth local inverse.

We now consider a point $(u_*,v_*)$ where the Jacobian $j$ vanishes on the type-change line of the Chaplygin equation \eqref{chap}; that is, we set $u_*=0$. Since equation \eqref{chap} is invariant under translations in $v$, we may make the translation $v-v_*$ and assume without loss of generality that $v_*=0$.

Suppose that the Cauchy problem for equation \eqref{chap} is given analytic initial data with expansions near zero of the form
\begin{equation}
\begin{aligned}
B(0,v)&=b_{00}+y_*v+b_{02}v^2+v^3h_0(v),\\
B_u(0,v)&=x_*+b_{11}v+b_{12}v^2+v^3h_1(v),
\end{aligned}
\label{cauchy}
\end{equation}
where $h_0(v)$ and $h_1(v)$ are arbitrary functions analytic near zero. The Cauchy--Kowalevski theorem (see, e.g., \cite[Chap.~I, \S\,7]{courant}) then guarantees a unique analytic solution $B=B(u,v)$ of equation \eqref{chap} in a sufficiently small open neighborhood of $(0,0)$. This is why we assumed at the end of the Introduction that the Chaplygin function is analytic.

For arbitrary smooth initial data, the existence of a smooth solution in an open neighborhood of the origin is not guaranteed, even when $K(u)=u$. For example, take $B(0,v)=v^2$, $B_u(0,v)=v^3h_1(v)$, where $h_1$ is smooth but nonanalytic at zero. If a smooth solution existed in such a neighborhood, the analyticity of the first initial datum would imply the analyticity of $B_u(0,v)$ by \cite[Theorem~4.1]{matsuzawa1972}. This would contradict the choice of the second initial datum. In this example, $b_{11}=0$ and $b_{02}=1$, so restrictions on the initial coefficients do not remove this obstruction. In the elliptic region, every sufficiently smooth solution of the Chaplygin equation \eqref{chap} is necessarily analytic (see \cite{picard1890} after the analytic change of variable $t=\int_{u_0}^{u}\sqrt{K(s)}\,ds$, $u_0>0$).

Expand the solution $B=B(u,v)$ in a convergent Taylor series near the origin:
\[
B(u,v)=\sum_{i,j\ge0}b_{ij}u^iv^j,\qquad
b_{ij}=\frac{\partial_u^i\partial_v^j B(0,0)}{i!j!}.
\]
Substitution into equation \eqref{chap} gives
\begin{equation}
b_{i+2,j}=
-\frac{(j+2)(j+1)}{(i+2)(i+1)}
\sum_{m=1}^{i}\frac{K^{(m)}(0)}{m!}\,b_{i-m,j+2},
\qquad i,j\ge0.
\label{recurrence}
\end{equation}
For $i=0$, we have $b_{2,j}=0$. All coefficients with $i\ge2$ are determined by the coefficients of the series \eqref{cauchy}.

The condition $j(0,0)=0$ implies $b_{11}=0$. The equation also gives $b_{20}=0$. We assume that
\begin{equation}
	b_{02}\ne0.
	\label{nondegenerate}
\end{equation}
The genericity of this case will be defined and established in the next section. The approach used here is discussed in Remark~4.

Differentiating the Jacobian \eqref{jacobian} at the origin gives
\[
j_u(0,0)=-K'(0)B_{vv}(0,0)^2<0,\qquad j_v(0,0)=0.
\]
By the implicit function theorem, the equation $j=0$ defines an analytic curve $u=\gamma(v)$ near the origin, with $\gamma(0)=\gamma'(0)=0$. Along this curve,
$K(u)=-(B_{uv}/B_{vv})^2\le0$. Since $K(0)=0$ and $K$ is strictly increasing in the neighborhood under consideration, the curve lies in the region $u\le0$ and is tangent to the line $u=0$ at the origin. A similar tangency of the critical curve of the hodograph transformation to the sonic line, together with the geometry of the mapping, was studied earlier in \cite[Sec.~IV, Eqs.~(12)--(14); Sec.~V, Theorem~20]{schot1958}.

From \eqref{recurrence} we obtain the following relations among the Taylor coefficients $b_{ij}$:
\[
b_{30}=-\frac{K'(0)b_{02}}3,\qquad
b_{31}=-K'(0)b_{03},\qquad
b_{40}=-\frac{K''(0)b_{02}+2K'(0)b_{12}}{12}.
\]
Consequently, near $(0,0)$ the solutions \eqref{potential} of the linear system \eqref{lsystem} have the convergent power series expansions
\begin{equation}
\begin{aligned}
\Delta x={}&-K'(0)b_{02}u^2+b_{12}v^2
-\frac{K''(0)b_{02}+2K'(0)b_{12}}3u^3\\
&-3K'(0)b_{03}u^2v+b_{13}v^3
+O\bigl((|u|+|v|)^4\bigr),\\
\Delta y={}&2b_{02}v+2b_{12}uv+3b_{03}v^2
-K'(0)b_{03}u^3\\
&+3b_{13}uv^2+4b_{04}v^3
+O\bigl((|u|+|v|)^4\bigr).
\end{aligned}
\label{xyexpansion}
\end{equation}

Since $\partial_v\Delta y(0,0)=2b_{02}\ne0$, the implicit function theorem applies to the second relation in \eqref{xyexpansion}. Hence $\Delta y$ can be used as a coordinate in the hodograph plane. With $\Delta y$ fixed, only one equation remains to determine $u$. By the implicit function theorem, we obtain the representation
\begin{equation}
\begin{aligned}
v={}&\frac{\Delta y}{2b_{02}}
-\frac{b_{12}}{2b_{02}^2}u\Delta y
-\frac{3b_{03}}{8b_{02}^3}(\Delta y)^2
+\frac{b_{12}^2}{2b_{02}^3}u^2\Delta y\\
&+\left(\frac{9b_{12}b_{03}}{8b_{02}^4}
-\frac{3b_{13}}{8b_{02}^3}\right)u(\Delta y)^2\\
&+\left(\frac{9b_{03}^2}{16b_{02}^5}
-\frac{b_{04}}{4b_{02}^4}\right)(\Delta y)^3
+\frac{K'(0)b_{03}}{2b_{02}}u^3
+O\bigl((|u|+|\Delta y|)^4\bigr).
\end{aligned}
\label{vexpansion}
\end{equation}
Substituting \eqref{vexpansion} into the first relation in \eqref{xyexpansion}, we obtain $\Delta x=F(u,\Delta y)$, where
\begin{equation}
\begin{aligned}
F(u,\Delta y)={}&-K'(0)b_{02}u^2
+\frac{b_{12}}{4b_{02}^2}(\Delta y)^2\\
&-\frac{K''(0)b_{02}+2K'(0)b_{12}}3u^3
-\frac{3K'(0)b_{03}}{2b_{02}}u^2\Delta y\\
&-\frac{b_{12}^2}{2b_{02}^3}u(\Delta y)^2
+\left(\frac{b_{13}}{8b_{02}^3}
-\frac{3b_{12}b_{03}}{8b_{02}^4}\right)(\Delta y)^3\\
&+O\bigl((|u|+|\Delta y|)^4\bigr).
\end{aligned}
\label{Fexpansion}
\end{equation}

By Hadamard's lemma (see, e.g., \cite[Chap. II, \S\,6, Lemma 6.10]{golubitsky}),
\[
F(u,0)=-K'(0)b_{02}u^2A(u),\qquad A(0)=1,
\]
where $A(u)$ is analytic near zero.
Since $A(u)$ is analytic and $A(0)=1$, it is positive in a sufficiently small neighborhood of zero. Its positive square root is also analytic. Introduce the change of variable
\begin{equation}
\omega=u\sqrt{A(u)}.
\tag{\ref{Fexpansion}a}\label{omegachange}
\end{equation}
Since $\omega_u(0)=1$, this change of variable is invertible.
The inverse series begins with
\[
u=\omega-\left(\frac{K''(0)}{6K'(0)}
+\frac{b_{12}}{3b_{02}}\right)\omega^2+O(\omega^3).
\]
In the new variables, $\Delta x=G(\omega,\Delta y)$, where $G(\omega,\Delta y)$ is analytic near the origin, and
\[
G(\omega,0)=-K'(0)b_{02}\omega^2.
\]

Next, set
\begin{equation}
\omega=W+h(\Delta y),
\tag{\ref{Fexpansion}b}\label{Wchange}
\end{equation}
where the function $h(\Delta y)$ is defined by the condition $G_\omega(h(\Delta y),\Delta y)=0$.
Since
\[
G_\omega(0,0)=0,\qquad
G_{\omega\omega}(0,0)=-2K'(0)b_{02}\ne0,
\]
there exists a unique analytic function $h(\Delta y)$ such that $h(0)=0$.
It follows from \eqref{Fexpansion} that
\[
h(\Delta y)=
-\frac{b_{12}^2}{4K'(0)b_{02}^4}(\Delta y)^2
+O((\Delta y)^3).
\]
This change of variable eliminates the term linear in $W$:
\begin{equation}
\begin{aligned}
\Delta x={}&
\frac{b_{12}}{4b_{02}^2}(\Delta y)^2
+\sum_{j\ge3}w_{0j}(\Delta y)^j\\
&+W^2\left[-K'(0)b_{02}
-\frac{3K'(0)b_{03}}{2b_{02}}\Delta y
+\sum_{j\ge2}w_{2j}(\Delta y)^j\right]\\
&+\sum_{i\ge3}W^i\sum_{j\ge1}w_{ij}(\Delta y)^j.
\end{aligned}
\label{Wexpansion}
\end{equation}
\[
w_{03}=\frac{b_{13}}{8b_{02}^3}
-\frac{3b_{12}b_{03}}{8b_{02}^4},\qquad
w_{31}=K'(0)\left(
\frac{3b_{12}b_{03}}{b_{02}^2}-\frac{b_{13}}{b_{02}}\right).
\]

Set
\[
s=\frac{\Delta x}{K'(0)b_{02}}.
\]
Write the right-hand side of \eqref{Wexpansion} as $H(\Delta y)+W^2 Q(W,\Delta y)$, where $H(\Delta y)$ and $Q(W,\Delta y)$ are analytic near the origin, $Q(0,0)=-K'(0)b_{02}$, and $Q(W,0)=-K'(0)b_{02}$. The locally invertible analytic changes of variables
\begin{equation}
R=W\sqrt{-\frac{Q(W,\Delta y)}{K'(0)b_{02}}},
\qquad
S=s-\frac{H(\Delta y)}{K'(0)b_{02}}
\label{RSexact}
\end{equation}
therefore yield the canonical fold equation ($A_2$):
\[
R^2+S=0.
\]

Since $Q(W,0)=-K'(0)b_{02}$ and $H(0)=0$, it follows that $R(W,0)=W$ and $S(s,0)=s$. The identity
\[
s-\frac{H(\Delta y)+W^2Q(W,\Delta y)}{K'(0)b_{02}}
=R(W,\Delta y)^2+S(s,\Delta y)
\]
shows how the family on the left-hand side is obtained from the $R$-versal deformation $R^2+S$ of the germ $W^2$ at zero \cite[\S\,8, Corollary~8.4]{arnold1972}.
This construction implements the one-dimensional Morse lemma with the parameter $\Delta y$ \cite[Chap.~I, \S\,9, Sec.~9.6]{agv1982}.

Let $r_{ij}$ and $s_i$ denote the Taylor coefficients of the changes of variables \eqref{RSexact}. The following convergent expansions then hold near the origin:
\begin{equation}
\begin{aligned}
R={}&W\left[1+\sum_{j\ge1}r_{1j}(\Delta y)^j\right]
+\sum_{i\ge2,\ j\ge1}r_{ij}W^i(\Delta y)^j,\\
S={}&s+\sum_{i\ge1}s_i(\Delta y)^i.
\end{aligned}
\label{RSseries}
\end{equation}
By comparing \eqref{Wexpansion} and \eqref{RSseries}, we uniquely determine all coefficients in the expansions \eqref{RSseries} of the changes of variables \eqref{RSexact}. In particular,
\[
s_1=0,\qquad
s_2=-\frac{b_{12}}{4K'(0)b_{02}^3},\qquad
s_3=\frac{3b_{12}b_{03}-b_{02}b_{13}}
{8K'(0)b_{02}^5},
\]
\[
r_{11}=\frac{3b_{03}}{4b_{02}^2},\qquad
r_{21}=\frac{b_{02}b_{13}-3b_{12}b_{03}}{2b_{02}^3}.
\]

\begin{theorem}
\label{thfold}
Let $K(u)$ be analytic and satisfy conditions \eqref{Kcond}, and let $B=B(u,v)$ be an analytic solution of the Chaplygin equation \eqref{chap} near $(0,0)$. Suppose that $j(0,0)=0$ and $B_{vv}(0,0)\ne0$.
Then, near the point of gradient catastrophe $(x_*,y_*)$, the invertible analytic changes of variables \eqref{vexpansion}, \eqref{omegachange}, \eqref{Wchange}, and \eqref{RSexact} implicitly express the solutions of the quasilinear system \eqref{system}, which is equivalent to the nonlinear equation \eqref{nonlinear}, in terms of solutions of the canonical fold equation \eqref{tsa2}.
\end{theorem}

For $S<0$, the canonical equation determines two local real branches of solutions that merge at $S=0$. For $S>0$, there are no local real branches. The image of the critical curve is given by the equation $\Delta x=H(\Delta y)$. As $(x_*,y_*)$ is approached through regular points of either branch, the following asymptotic relation holds:
\[
|u_x|\sim
\frac{1}{2\sqrt{|K'(0)b_{02}|}\sqrt{|\Delta x-H(\Delta y)|}}.
\]

Note that in gas dynamics, a technically similar problem concerning the change of type at zero density leads to a cusp singularity ($A_3$) rather than a fold ($A_2$) \cite{ss2020, mss2026}.

\begin{example}
Consider the exact solution of equation \eqref{chap}:
\begin{equation}
\begin{aligned}
B(u,v)={}&b_{00}+x_*u+y_*v\\
&+b_{02}\left[
v^2-2\int_0^u\left(\int_0^s K(\tau)\,d\tau\right)ds
\right],\qquad b_{02}\ne0.
\end{aligned}
\label{exactexample}
\end{equation}
Relations \eqref{potential} take the form
\begin{equation}
\Delta x=-2b_{02}\int_0^u K(\tau)\,d\tau,\qquad
\Delta y=2b_{02}v.
\label{examplehodograph}
\end{equation}
Under conditions \eqref{Kcond}, the expression
\[
\frac{2}{K'(0)u^2}\int_0^u K(\tau)\,d\tau
\]
is analytic near zero, after cancellation of the common factor $u^2$, and equals $1$ at $u=0$.
In the formula
\[
\omega=u\sqrt{
\frac{2}{K'(0)u^2}\int_0^u K(\tau)\,d\tau},\qquad\omega(0)=0,
\]
we take its positive square root. The resulting change of variable is analytic and locally invertible, since $\omega_u(0)=1$.
The rescalings
\[
\xi=-\frac{\Delta x}{K'(0)b_{02}},
\qquad \eta=\frac{\Delta y}{2b_{02}}
\]
transform \eqref{examplehodograph} into the canonical fold mapping
\[
\xi=\omega^2,\qquad \eta=v.
\]
\end{example}

\section{Genericity of the fold on a compact set}
\label{secgeneric}

We use the approach of \cite{shavgeneric}, in which the genericity of singularities on a compact set was established for systems of equations of one-dimensional gas dynamics and nonlinear geometrical optics.

Let $\Omega$ be a sufficiently small open neighborhood of the origin in which the function $K(u)$, satisfying conditions \eqref{Kcond}, is analytic and vanishes only at $u=0$. Equip the space of smooth maps $f:(u,v)\mapsto(x,y)$ on $\Omega$ with the Whitney $C^\infty$ topology (see, e.g., \cite[Chap. II, \S\,3, Definition 3.1]{golubitsky}), also referred to as the strong or fine Whitney topology. Equip the subspace of analytic maps with the induced topology: its open sets are the intersections of open sets in the space of smooth maps with the class of analytic maps. The $1$-jet extension of $f$ is given by
\[
j^1f(u,v)=\bigl(u,v,x(u,v),y(u,v),x_u(u,v),x_v(u,v),y_u(u,v),y_v(u,v)\bigr).
\]
The space $J^1=J^1(\Omega,\mathbb R^2)$ of $1$-jets is eight-dimensional. The differential of $j^1f$ involves second derivatives of $x,y$. In this jet space, introduce the function
\[
\mathcal F=-K(u)y_v^2-y_u^2
\]
and let $L_K=\{\mathcal F=0\}$. This function arises from the Jacobian \eqref{jacobian} of the hodograph transformation. However, the following lemma is stated and proved independently of solutions of equation \eqref{chap}.

The stratification of $L_K$ is as follows:
\[
\begin{aligned}
L_1^\pm=\{\mathcal F=0,\ \pm y_v>0\}, & \dim = 7,  & \operatorname{codim}=1.\\
L_2^\pm=\{\pm u>0,\ y_u=y_v=0\}, & \dim = 6,  & \operatorname{codim}=2.\\
L_0=\{u=0,\ y_u=y_v=0\}, & \dim = 5, & \operatorname{codim}=3.
\end{aligned}
\]
On $L_1^\pm$, the differential of $\mathcal F$ is nonzero: if $y_u\ne0$, then $\partial\mathcal F/\partial y_u=-2y_u\ne0$, whereas if $y_u=0$, then $u=0$ and $\partial\mathcal F/\partial u=-K'(0)y_v^2\ne0$. Thus the single equation $\mathcal F=0$ defines a smooth hypersurface of codimension one.

\begin{lemma}
The analytic maps $f$ on $\Omega$ whose $1$-jet extensions $j^1f$ are transverse to all strata of $L_K$ at points over the line $u=0$ form an open and dense set in the specified space of analytic maps. The transversality condition is that $y_u$ and $y_v$ have no common zeros on the line $u=0$:
\begin{equation}
\{(0,v)\in\Omega:y_u(0,v)=0\}\cap\{(0,v)\in\Omega:y_v(0,v)=0\}=\varnothing.
\label{maptransverse}
\end{equation}
\end{lemma}
\begin{proof}
Let us establish the transversality condition. Only the strata $L_1^\pm$ and $L_0$ intersect the hyperplane $u=0$.

For the proof below, it is essential that the required transversality is equivalent to the absence of intersections with $L_0$, as we shall show. Thom's theorem is applied only to the smooth submanifold $L_0$, and Whitney condition $(a)$ is not required for this application. Nevertheless, the condition holds: the tangent space to $L_0$ is spanned by the directions of the five free coordinates $v$, $x$, $y$, $x_u$, and $x_v$. It is therefore contained in the tangent spaces to $L_1^\pm$ and in their limits. This is precisely Whitney condition~(a) for each pair $(L_1^\pm,L_0)$ \cite[section ``Terminology'', condition~$(a)$]{trotman}.

The stratum $L_0$ is a closed smooth submanifold. Consider a point $q\in L_1^\pm$ over $u=0$ and find the tangent space to the stratum at this point. The coordinates $u$, $y_u$, and $y_v$ in the $1$-jet space are independent. Hence the differential of $\mathcal F$, whose zero level set defines $L_K$, is
\[
d\mathcal F=-K'(u)y_v^2\,du-2y_u\,d y_u-2K(u)y_v\,d y_v.
\]
At $q$, we have $K(0)=0$, $y_u=0$, and $y_v\ne0$, whence
\[
d\mathcal F_q=-K'(0)y_v^2\,du\ne0.
\]
The tangent space to a regular level set is the kernel of the differential of its defining function. Consequently,
\[
T_qL_1^\pm=\ker d\mathcal F_q
=\{\xi\in T_qJ^1:\ du_q(\xi)=0\}.
\]
The condition $du_q(\xi)=0$ means that the $u$-component of the vector $\xi$ vanishes. This is one independent linear constraint on eight components, so $T_qL_1^\pm$ is a seven-dimensional hyperplane.

For transversality at a point $p=(0,v_0)$ with $q=j^1f(p)\in L_1^\pm$, the sum of $T_qL_1^\pm$ and the image of the differential $d(j^1f)_p$ must be the entire eight-dimensional space $T_qJ^1$. Since $T_qL_1^\pm$ is a seven-dimensional hyperplane, it suffices to find a vector in the image of the differential that does not belong to $T_qL_1^\pm$. The hyperplane and this vector together span the entire space $T_qJ^1$.

Fix $v=v_0$ and consider the curve $u\mapsto j^1f(u,v_0)$. Its tangent vector at $u=0$ belongs to the image of the differential of $j^1f$ and has $u$-component $1$, since the first coordinate of $j^1f(u,v_0)$ is $u$. This vector does not lie in the tangent hyperplane to the stratum, which proves transversality. Equivalently, transversality can be verified using the function $\mathcal F$:
\[
\left.\frac{\partial}{\partial u}
\bigl(-K(u)y_v(u,v)^2-y_u(u,v)^2\bigr)\right|_{(0,v_0)}
=-K'(0)y_v(0,v_0)^2\ne0.
\]

Now let $p=(0,v_*)$ and suppose that $j^1f(p)\in L_0$. Transversality at this point means that
\[
d(j^1f)_p(T_p\Omega)+T_{j^1f(p)}L_0
=T_{j^1f(p)}J^1.
\]
The tangent space to $L_0$ has dimension five, and the image of the differential of $j^1f$ has dimension at most two. The dimension of the left-hand side therefore does not exceed $5+2=7<8$. Hence transversality at a point of intersection with $L_0$ is impossible. In the absence of intersections, transversality to $L_0$ holds because there are no intersection points at which the equality needs to be verified. Thus the required transversality is equivalent to the condition $j^1f(\Omega)\cap L_0=\varnothing$, i.e., to $y_u(0,v)=0\Rightarrow y_v(0,v)\ne0$. This establishes the transversality condition stated in the lemma.

We prove openness. Since $L_0$ is closed, its complement in the $1$-jet space is open. By the definition of the Whitney $C^1$ topology, all smooth maps $g:\Omega\to\mathbb R^2$ for which $j^1g(\Omega)\cap L_0=\varnothing$ form an open set \cite[Chap.~II, \S\,3, Definition~3.1]{golubitsky}. This set is also open in the Whitney $C^{\infty}$ topology, and its intersection with the space of analytic maps is open in the induced topology \cite[Chap.~2, \S\,1, p.~36]{hirsch}. This proves openness.

We prove density. We show that every open neighborhood of an arbitrary analytic map $f$ contains an analytic map satisfying the condition of the lemma. By Thom's jet transversality theorem, the smooth maps $g$ for which $j^1g$ is transverse to $L_0$ form a residual set \cite[Chap.~3, \S\,2, Theorem~2.8]{hirsch}. The space of smooth maps with the Whitney $C^\infty$ topology is a Baire space \cite[Chap.~II, \S\,3, Proposition~3.3]{golubitsky}: every countable intersection of open dense sets is dense. Hence the residual set obtained from Thom's theorem is dense. Since $\operatorname{codim}L_0=3>\dim\Omega=2$, the jet extension $j^1g$ can be transverse to $L_0$ only if there are no intersections: $j^1g(\Omega)\cap L_0=\varnothing$.

By the definition of the induced topology, a given open neighborhood of the analytic map $f$ has the form $V\cap C^\omega(\Omega,\mathbb R^2)$, where $V$ is open in the space of smooth maps with the Whitney $C^\infty$ topology \cite[Chap.~2, \S\,1, p.~36]{hirsch}. Choose a smooth map $f_1$ in $V$ for which $j^1f_1(\Omega)\cap L_0=\varnothing$.

By the openness already proved, we can choose a neighborhood of $f_1=(x_1,y_1)$ contained in $V$ and consisting of maps satisfying the condition of the lemma. It contains a basic neighborhood defined by bounds on the differences between the maps and their derivatives up to some finite order $s$. These bounds are given by a positive continuous function $\varepsilon(u,v)$ specifying the permitted deviations.

The open set $\Omega\subset\mathbb R^2$ is a second-countable real-analytic manifold. Choose locally finite open covers $\{U_i\}$ and $\{V_i\}$ of $\Omega$, where $V_i\Subset U_i\subset\Omega$, and positive numbers $c_i<\min_{\overline{V_i}}\varepsilon$. Applying Proposition~8 of \cite{grauert} separately to the smooth functions $x_1,y_1$, we obtain analytic functions $x_2,y_2$ such that, on each $V_i$, the differences $x_2-x_1$, $y_2-y_1$ and all their partial derivatives up to order $s$ are less than $c_i$ in absolute value.

Since the sets $V_i$ cover $\Omega$, these differences and their derivatives are less than $\varepsilon(u,v)$ in absolute value throughout $\Omega$. Hence $f_2=(x_2,y_2)$ belongs to the chosen neighborhood of $f_1$, and thus to the original neighborhood of $f$, and satisfies the condition of the lemma. This proves density.
\end{proof}

We now turn to solutions of equation \eqref{chap}. For these solutions, $y=B_v$, so that $y_u=B_{uv}$ and $y_v=B_{vv}$. Fix a compact set $k\subset\Omega$ containing the point $(0,0)$ and let $I=k\cap\{u=0\}$. Consider the space of solutions of equation \eqref{chap} that are analytic on $\Omega$. Its topology is defined by the seminorms
\[
\sup_k|\partial_u^p\partial_v^q B|,
\qquad p,q\ge0.
\]
This is the topology of uniform convergence of all derivatives on a fixed compact set. On a compact set, replacing positive constants by positive continuous functions in the bounds on deviations does not change the resulting topology. Indeed, a positive continuous function $\varepsilon$ attains a positive minimum $\varepsilon_0=\min_k\varepsilon>0$ on $k$. Thus, if the deviations of all derivatives being controlled, up to some fixed finite order, are less than $\varepsilon_0$, they are less than $\varepsilon(u,v)$ at every point of $k$. Conversely, a positive constant function is itself an admissible choice of $\varepsilon$. The topologies therefore coincide, even though individual neighborhoods defined by variable and constant bounds on deviations may differ.

\begin{samepage}
\begin{theorem}
In the specified space of solutions,\label{thgeneric} the set of solutions for which $B_{uv}$ and $B_{vv}$ have no common zeros on $I$, i.e., for which
\begin{equation}
\{(0,v)\in I:B_{uv}(0,v)=0\}\cap\{(0,v)\in I:B_{vv}(0,v)=0\}=\varnothing,
\label{solutiontransverse}
\end{equation}
holds, is open and dense. For each such solution, the $1$-jet extension of the map $f=(B_u,B_v)$ is transverse to the strata of $L_K$ at points over $I$. Every critical point of this map on $I$ is a fold point.
\end{theorem}
\end{samepage}
\begin{proof}
First suppose that condition \eqref{solutiontransverse} holds on $I$. By criterion \eqref{maptransverse}, the map $j^1f$, where $f=(B_u,B_v)$, is transverse to the strata of $L_K$ at all points over $I$. On the line $u=0$ we have $B_{uu}=0$ and $j=-B_{uv}^2$. Thus both conditions $B_{uv}=0$ and $B_{vv}\ne0$ hold at every critical point $(0,v_*)\in I$. After a translation in $v$ to this point, Theorem~\ref{thfold} applies, and hence $(0,v_*)$ is a fold point.

We prove density. We follow the scheme of the proof of the parametric transversality theorem \cite[Chap. 3, \S\,2, Theorem 2.7]{hirsch}. Fix an arbitrary analytic solution $B$ on $\Omega$ and consider the two-parameter family of functions
\begin{equation}
B_{\lambda_1,\lambda_2}
=B+\lambda_1uv+\frac{\lambda_2}{2}\left[
v^2-2\int_0^u\left(\int_0^s K(\tau)\,d\tau\right)ds
\right].
\label{perturbation}
\end{equation}
Both added functions are analytic on $\Omega$ and satisfy equation \eqref{chap}. Since equation \eqref{chap} is linear, the family of functions \eqref{perturbation} also satisfies equation \eqref{chap}.

Taking the following second derivatives of \eqref{perturbation}, we obtain
\[
(B_{\lambda_1,\lambda_2})_{uv}=B_{uv}+\lambda_1,\qquad
(B_{\lambda_1,\lambda_2})_{vv}=B_{vv}+\lambda_2.
\]
Now consider the map
\[
\Phi(v)=
\bigl(-B_{uv}(0,v),-B_{vv}(0,v)\bigr).
\]
Condition \eqref{solutiontransverse} fails on $I$ precisely for the pairs $(\lambda_1,\lambda_2)$ that coincide with the values of $\Phi$ at one or more points $v$ satisfying $(0,v)\in I$. The map $\Phi$ is defined and smooth on the open set $\{v:(0,v)\in\Omega\}$. Its differential has rank at most one and therefore nowhere maps the tangent line onto the entire parameter plane. Thus all values in the image of $\Phi$ are critical. By Sard's theorem \cite[Chap.~3, \S\,1]{hirsch}, the image of $\Phi$ has measure zero in the plane. Every neighborhood of $(0,0)$ in the parameter plane contains pairs outside this image. For each such pair, \eqref{solutiontransverse} holds at every point of $I$.

For any $p,q\ge0$, it follows from \eqref{perturbation} that
\[
\sup_k
|\partial_u^p\partial_v^q(B_{\lambda_1,\lambda_2}-B)|
\longrightarrow0
\quad\text{as }(\lambda_1,\lambda_2)\to(0,0).
\]
Thus, as $(\lambda_1,\lambda_2)\to(0,0)$, each derivative $\partial_u^p\partial_v^q B_{\lambda_1,\lambda_2}$ converges uniformly on $k$ to the corresponding derivative of the solution $B$. This follows from the linear dependence of the perturbation on the parameters and the boundedness of the derivatives of the added functions on the compact set $k$. Consequently, every given neighborhood of the original solution $B$ contains a solution \eqref{perturbation} satisfying \eqref{solutiontransverse} on $I$. This proves density.

Note that the selected parameters ensure that condition \eqref{solutiontransverse} holds on the entire line $\Omega\cap\{u=0\}$ and that the convergence of all derivatives established above holds on every compact set $k\subset\Omega$. Therefore the solutions satisfying \eqref{solutiontransverse} on this entire line are also dense in the space of analytic solutions on $\Omega$ equipped with the topology of uniform convergence of all derivatives on every compact set.

We prove openness using the Weierstrass extreme value theorem and the triangle inequality. Fix a solution $B$ satisfying condition \eqref{solutiontransverse} at every point of $I$. This condition is equivalent to the inequality
\[
B_{uv}(0,v)^2+B_{vv}(0,v)^2>0
\qquad\text{on }I.
\]
The set $I$ is compact and the derivatives are continuous. Therefore,
\[
m=\min_{(0,v)\in I}
\bigl(B_{uv}(0,v)^2+B_{vv}(0,v)^2\bigr)>0.
\]
\[
M=\max_{(0,v)\in I}
\bigl(|B_{uv}(0,v)|+|B_{vv}(0,v)|\bigr)<\infty.
\]

Choose
\[
0<\delta<\min\left\{1,\frac{m}{4(M+1)}\right\}
\]
and consider the solutions $\widetilde B$ satisfying the inequalities
\[
\sup_k|\widetilde B_{uv}-B_{uv}|<\delta,
\qquad
\sup_k|\widetilde B_{vv}-B_{vv}|<\delta.
\]
These inequalities define an open neighborhood of $B$ in the space of solutions under consideration.

All subsequent estimates refer to points $(0,v)\in I$. Expanding the square yields
\[
\widetilde B_{uv}^{\,2}-B_{uv}^2
=
2B_{uv}(\widetilde B_{uv}-B_{uv})
+(\widetilde B_{uv}-B_{uv})^2.
\]
Since $I\subset k$, we have
\[
|\widetilde B_{uv}^{\,2}-B_{uv}^2|
\le2|B_{uv}|\delta+\delta^2.
\]
\[
|\widetilde B_{vv}^{\,2}-B_{vv}^2|
\le2|B_{vv}|\delta+\delta^2.
\]
Adding the estimates, we obtain
\[
\left| \widetilde B_{uv}^{\,2}+\widetilde B_{vv}^{\,2}
-B_{uv}^2-B_{vv}^2 \right| \le 2M\delta+2\delta^2 <2(M+1)\delta<\frac m2.
\]
Consequently, at every point of $I$,
\[
\widetilde B_{uv}^{\,2}+\widetilde B_{vv}^{\,2}
>
B_{uv}^2+B_{vv}^2-\frac m2
\ge\frac m2>0.
\]
Thus the derivatives $\widetilde B_{uv}$ and $\widetilde B_{vv}$ do not vanish simultaneously anywhere on $I$. Condition \eqref{solutiontransverse} holds for every solution in the neighborhood constructed above. This proves openness.
\end{proof}

\section{Concluding remarks}
\label{secconcl}

\begin{remark}
The transversality condition of the lemma has a direct geometric meaning for the maps $f=(B_u,B_v)$ associated with solutions of the Chaplygin equation. Consider a critical point of this map on the line $u=0$. Translate it to the origin by a shift in $v$.
	
On the type-change line, the Chaplygin equation yields $B_{uu}=0$, and the Jacobian is $j=-B_{uv}^2$. Therefore $B_{uv}=0$ at the critical point under consideration. If the condition of the lemma holds, we also have $B_{vv}\ne0$, whence
	\[
	df(0,0)=
	\begin{pmatrix}
		0&0\\
		0&B_{vv}(0,0)
	\end{pmatrix}.
	\]
The differential therefore has rank one. Its kernel at the origin consists of the vectors $(a,0)$, $a\in\mathbb R$, and thus coincides with the direction of the $u$-axis. Along the line $v=0$ through the origin, the increment in $v$ is zero. Since $x_u(0,0)=y_u(0,0)=0$, the expansions of $x(u,0)-x_*$ and $y(u,0)-y_*$ contain no terms linear in $u$.
	
On the other hand, differentiating the Jacobian gives
	\[
	j_u(0,0)=-K'(0)B_{vv}(0,0)^2\ne0,
	\qquad j_v(0,0)=0.
	\]
By the implicit function theorem, the critical points near the origin form a smooth curve $u=\gamma(v)$, with $\gamma(0)=\gamma'(0)=0$. Its tangent is directed along the $v$-axis, whereas the kernel of the differential is directed along the $u$-axis. Thus the kernel of the differential is transverse to the critical curve. When the differential has rank one and $dj(0,0)\ne0$, transversality of the kernel of the differential to the critical curve is a geometric criterion for a fold \cite[Proposition~2.2]{saji}.
	
The quadratic nature of the singularity can be seen directly from the equation. Differentiating it with respect to $u$ and evaluating at the origin, we obtain
	\[
	x_{uu}(0,0)=B_{uuu}(0,0)
	=-K'(0)B_{vv}(0,0)\ne0.
	\]
Thus, in the kernel direction, the linear term vanishes but a nonzero quadratic term remains:
	\[
	x(u,0)-x_*=
	-\frac{K'(0)B_{vv}(0,0)}2\,u^2+O(u^3).
	\]
In the other direction, the linear dependence remains nondegenerate, since $y_v(0,0)=B_{vv}(0,0)\ne0$. The transformations constructed in Theorem~\ref{thfold} reduce this map to the normal form of the fold.
	
Transversality of the $1$-jet extension $j^1f$ to the strata of $L_K$ is a condition in the $1$-jet space. By contrast, transversality of the kernel of $df$ to the critical curve is a condition in the $(u,v)$-plane. For the maps $f=(B_u,B_v)$, the relation between these conditions follows from the Chaplygin equation. The condition of the lemma does not require the existence of critical points: it guarantees that each such point, if any, is a fold.
\end{remark}

\begin{remark}
In general, the density assertion in Theorem~\ref{thgeneric} does not extend from a compact set to an open neighborhood equipped with the Whitney $C^\infty$ topology.

Choose a bounded open rectangle $\Omega$ containing the origin whose closure lies in the region where $K$ is analytic and $K'$ is positive. By compactness of $\overline\Omega$, there exists $c>0$ such that $K'(u)\ge c$ on $\overline\Omega$. Consider a neighborhood of the zero solution consisting of analytic solutions of the Chaplygin equation for which
\[
|\partial_u^p\partial_v^q B(u,v)|
<
\operatorname{dist}\bigl((u,v),\partial\Omega\bigr),
\qquad p+q\le2.
\]
These inequalities define an open neighborhood of the zero solution in the Whitney topology \cite[Chap.~II, \S\,3]{golubitsky}. Since the distance to the boundary tends to zero as the boundary is approached, $B$ and all its derivatives up to second order extend continuously to $\partial\Omega$ with zero values.

Multiplying the Chaplygin equation by $B_u$ and integrating by parts, we obtain
\[
\iint_\Omega (B_{uu}+K(u)B_{vv})B_u\,du\,dv =\frac12\iint_\Omega K'(u)B_v^2\,du\,dv=0.
\]
All boundary terms vanish because of the behavior of the derivatives on $\partial\Omega$ described above. Since $K'(u)\ge c>0$, the integrand $K'(u)B_v^2$ is nonnegative. The vanishing of the integral and the continuity of $B_v$ imply that $B_v\equiv0$ on $\Omega$. Thus, for each fixed $u$, the function $B(u,v)$ is constant in $v$. As a horizontal side of the rectangle is approached, its value tends to zero by the boundary behavior established above. This constant is therefore zero for every $u$, so $B\equiv0$.

Thus the neighborhood constructed above contains only the zero solution. It does not satisfy condition \eqref{solutiontransverse}. Consequently, the solutions satisfying this condition on $\Omega\cap\{u=0\}$ do not form a dense set in the specified topology, although the set remains open.

The same argument applies to the difference between any two solutions. Indeed, fix an analytic solution $B_0$ on the chosen rectangle and consider its neighborhood defined by the inequalities
\[
|\partial_u^p\partial_v^q(B-B_0)(u,v)|
<
\operatorname{dist}\bigl((u,v),\partial\Omega\bigr),
\qquad p+q\le2.
\]
By linearity of the equation, the difference $B-B_0$ is also a solution. The proof above yields $B-B_0\equiv0$. Consequently, this neighborhood contains only $B_0$. Thus the space of analytic solutions on the chosen open rectangle with the induced Whitney topology is discrete.

The results of the lemma and Theorem~\ref{thgeneric} should be distinguished. It is interesting to note that the result of this remark is consistent with the fact that, in the analytic case, the Whitney topology becomes discrete in a certain sense. This suggests that, in similar problems with analytic solutions $B$, the genericity of singularities will likewise be established only on compact sets.
\end{remark}

\begin{remark}
In the proof of Theorem~\ref{thgeneric}, there is no need to exclude the pair $\lambda_1=\lambda_2=0$ separately. For this pair, $B_{\lambda_1,\lambda_2}=B$. If the original solution $B$ already satisfies condition \eqref{solutiontransverse} on $I$, the zero pair is admissible.

Otherwise, $B_{uv}(0,v)$ and $B_{vv}(0,v)$ vanish simultaneously at some point $(0,v)\in I$. Then the pair $(0,0)$ lies in the image of $\Phi$. Choosing parameters outside the image of $\Phi$ therefore automatically excludes the zero pair.
\end{remark}

\begin{remark}
The approach used here \cite{ss2020,mss2026,shavgeneric,kudashev1995,suleimanov2009,suleimanov2012,shavlukov2024,ss2022,ss2024,shavlukov2025} takes into account the relations between the Taylor coefficients that follow from the Chaplygin equation and the vanishing of the Jacobian of the hodograph transformation. No additional equalities between the expansion coefficients are assumed.

Expand a solution $B=B(u,v)$ of the Chaplygin equation near a point $(u_*,v_*)$. Denote the coefficients of this expansion by
\[
b_{ij}=\frac{1}{i!j!}\partial_u^i\partial_v^j B(u_*,v_*).
\]
Then the condition that the Jacobian \eqref{jacobian} vanishes, i.e., $j(u_*,v_*)=0$, takes the form
\[
-4K(u_*)b_{02}^{\,2}-b_{11}^{\,2}=0,
\]
and the Chaplygin equation yields
\[
b_{20}=-K(u_*)b_{02}.
\]
If $K(u_*)>0$, then $b_{02}=b_{11}=0$. The Chaplygin equation also implies $b_{20}=0$. Consequently, the map $(B_u,B_v)$ has corank two at the point under consideration. If $K(u_*)<0$, then
\[
b_{11}=\pm2\sqrt{-K(u_*)}\,b_{02}.
\]
On the type-change line $u_*=0$, we necessarily have $b_{11}=0$, and the equality $b_{20}=0$ follows from the equation.

For a fixed solution $B$, the coefficients $b_{ij}$ are determined by the derivatives evaluated at $(u_*,v_*)$. Hence the above equalities constrain the position of this point in the $(u,v)$-plane. With $u_*=0$ fixed, the equality $b_{11}=0$ becomes a condition on $v_*$.

The equality $b_{02}=0$ follows neither from the Chaplygin equation nor from the vanishing of the Jacobian on the type-change line. Hence Section~\ref{secfold} considers the case $b_{02}\ne0$. Theorem~\ref{thgeneric} establishes its genericity in the sense specified in Section~\ref{secgeneric}. The requirement $b_{02}=0$ would be an additional equality. It is reasonable to expect that, under the additional conditions $b_{02}=0$, $b_{12}\ne0$, a two-dimensional section of the $D_5$ singularity can be described, as in the case $K(u)=u$ \cite[Remark 4]{shavfold}.

In the space of solutions considered in Theorem~\ref{thgeneric}, the solutions satisfying the established transversality condition at all points of $I$ form an open and dense set. Its complement is closed and nowhere dense. Additional equalities $b_{ij}=0$ that cause this condition to fail at some point of $I$ select solutions from this complement and hence define a nongeneric case in the original space of solutions. In particular, the equality $b_{02}=0$ at a critical point on $I$ represents an additional degeneracy that follows neither from the Chaplygin equation nor from the vanishing of the Jacobian of the hodograph transformation; it violates the transversality condition.

Indeed, let us now impose $y_v=0$ in the conditions of the lemma. By relations \eqref{potential} for the potential, this corresponds to the equality $b_{02}=0$. In this situation, only the stratum $L_0$ is relevant, and transversality to it is impossible. When we turn to solutions of the Chaplygin equation \eqref{chap}, this entails nongenericity. Consequently, other, more degenerate singularities will also be nongeneric. Thus the approach previously used in \cite{ss2020,mss2026,shavgeneric,kudashev1995,suleimanov2009,suleimanov2012,shavlukov2024,ss2022,ss2024,shavlukov2025} receives further justification by standard methods of singularity theory.

\end{remark}

\begin{remark}
Suppose that, instead of conditions \eqref{Kcond}, we have $K(0)=K'(0)=0$, $K''(0)\ne0$, and let $B$ be a smooth solution with $b_{11}=0$, $b_{02}b_{12}\ne0$. Expressing $v$ in terms of $u,\Delta y$, we obtain
\[
\Delta x=F(0,\Delta y)-\frac{K''(0)b_{02}}{3}u^3
-\frac{b_{12}^2}{2b_{02}^3}u(\Delta y)^2
+O\bigl((|u|+|\Delta y|)^4\bigr).
\]
By the theorem on versal deformations \cite[\S\,8]{arnold1972}, smooth invertible transformations yield a map of the form
\[
(p,q)\longmapsto
\bigl(p^3+\operatorname{sgn}K''(0)\,q^2p,q\bigr).
\]
For $K''(0)>0$, this normal form is called ``lips''; for $K''(0)<0$, it is called ``beaks'' (see, e.g., \cite[Theorem~2.3]{saji}).

If, on the other hand, $K(0)=K'(0)=K''(0)=0$ but $K'''(0)\ne0$, then
\[
F(u,0)=-\frac{b_{02}K'''(0)}{12}u^4+O(u^5).
\]
It appears possible in this case to describe singularities of types~16 and~17 in Rieger's classification, with the respective normal forms \cite[Proposition~3.6]{kabata2015}
\[
(p,q)\longmapsto\bigl(p^4+q^2p\pm p^5,q\bigr),
\qquad
(p,q)\longmapsto\bigl(p^4+q^2p,q\bigr).
\]

These singularities are unstable in the space of smooth maps from the plane to the plane. The modifications of the conditions on $K$ considered here go beyond the scope of our problem and the gas-dynamical derivation of the Chaplygin equation. We do not investigate these cases further here, but we consider this observation worth noting.
\end{remark}

\begin{remark}
The main results of the paper also extend to the equation
\[
K(w_x,w_y)w_{xx}+M(w_x,w_y)w_{yy}=0,
\]
where, in the hodograph plane and after introducing the potential, the functions $K(u,v)$ and $M(u,v)$ are analytic near the origin, $K(u,v)$ vanishes only at $u=0$, $K_u(0,v)>0$, and $M(u,v)$ does not vanish anywhere in the neighborhood under consideration.

In the hodograph plane, after introducing the potential, we obtain the equation
\[
B_{uu}+\frac{K(u,v)}{M(u,v)}B_{vv}=0
\]
with the same type-change line $u=0$ as the Chaplygin equation (5).

In the expression for the Jacobian \eqref{jacobian} and in the definition of the set $L_K$, it suffices to replace $K(u)$ by $K(u,v)/M(u,v)$. The stratification, the transversality condition, and the fold criterion remain unchanged. In the proof of density in Theorem~\ref{thgeneric}, the function multiplying the parameter $\lambda_2$ in the two-parameter family~\eqref{perturbation} should be replaced by an analytic solution of the new equation with initial conditions $B(0,v)=v^2/2$, $B_u(0,v)=0$. The Cauchy--Kowalevski theorem ensures the existence of such a solution in a sufficiently small neighborhood of the origin.

If, however, $M(0,0)=0$, it is possible to describe a singularity corresponding to a section of the hyperbolic umbilic ($D_4^{+}$). Indeed, in this case
\[
b_{20}=b_{11}=b_{02}=b_{21}=b_{12}=0,
\]
and, after an obvious scaling, the cubic terms in the expansion of $B$ take the form $p^3+q^3$, which, after a linear change of variables, corresponds to the genotype of the hyperbolic umbilic singularity. However, this singularity will not be generic. Indeed, decompose the set
\[
L=\{x_uy_v-x_vy_u=0\}
\]
into two strata corresponding to rank one and rank zero of the differential of the hodograph transformation. The singularity $D_4^+$ corresponds to the stratum
\[
L_0=\{x_u=x_v=y_u=y_v=0\},
\]
of dimension four. Transversality to this stratum at a point of intersection is impossible. Indeed, the transversality condition has the same form as before:
\[
d(j^1f)_p(T_p\Omega)+T_{j^1f(p)}L_0=T_{j^1f(p)}J^1.
\]
The dimension of the left-hand side is at most $2+4=6$, whereas the dimension of the right-hand side is eight. Consequently, this equality cannot hold and the genericity criterion is violated.
\end{remark}

\begin{remark}
A possible physical interpretation of the fold singularity described here in gas-dynamical problems is the unbounded growth of the magnitude of the acceleration of fluid particles as a point of gradient catastrophe is approached. The unbounded growth of the acceleration of fluid particles at an ordinary sonic limit point was established in \cite[Sec.~IV, Theorem~9; Sec.~V, Theorem~21]{schot1958}.

In \cite{tsien1944}, unbounded acceleration and pressure gradient are considered characteristic features of a limit line of the flow. The possibility that isentropic, irrotational flow breaks down before reaching this line is discussed. In \cite{tsienkuo1946}, the appearance of a limit line is associated with the breakdown of irrotational flow.

However, for the families of flows past profiles of bounded curvature considered in \cite[Chap.~5, \S\,20]{bers2016}, the formation of shock waves cannot be explained by the sudden appearance of a limit line. The monograph \cite[Vol.~II, Chap.~20, \S\,20.5]{shapiro1954} discusses two possible outcomes: the formation of shock waves or the physical impossibility of steady flow. The connection between the fold described in this paper and these physical phenomena requires further investigation.
\end{remark}

\begin{remark}
It is noted in \cite[Chap.~IV, \S\,22]{ovsyannikovlectures} that, for a polytropic gas, the analyticity of the Chaplygin function near zero can be shown, but no proof is given there. Let us show this.

Let the equation of state be
\[
p=A\rho^\gamma,\qquad A>0,\quad\gamma>1,
\]
where $p$ is the pressure and $\rho$ is the density. Denote the flow speed by $q$, the speed of sound by $c(q)$, and the values of the density and the speed of sound at $q=0$ by $\rho_0,c_0$. From the relation $c^2=A\gamma\rho^{\gamma-1}$ and the Bernoulli integral, we obtain
\[
c(q)^2=c_0^2-\frac{\gamma-1}{2}q^2,\qquad
\rho(q)=\rho_0\left(1-\frac{q^2}{q_m^2}\right)^{1/(\gamma-1)},
\qquad q_m^2=\frac{2c_0^2}{\gamma-1}.
\]
For $0<q<q_m$, these functions are analytic and positive. The sonic value $q_*$ is determined by $q_*=c(q_*)$, i.e., $q_*^2=2c_0^2/(\gamma+1)$. In the notation of \cite[Chap.~IV, \S\,22, Eqs.~(49)--(51)]{ovsyannikovlectures}, the variable $\zeta$ and the Chaplygin function are given by
\[
\zeta(q)=k_0\int_q^{q_*}\frac{\rho(s)}s\,ds,\qquad
K(\zeta(q))=\frac{1-q^2/c(q)^2}{k_0^2\rho(q)^2},
\qquad k_0>0,
\] where the constant $k_0$ can be chosen so that $K'(0)=1$.

The function $\zeta(q)$ is analytic on $(0,q_m)$, and
\[
\zeta'(q)=-k_0\frac{\rho(q)}q<0.
\]
As $q\to0+$, we have $\zeta(q)\to+\infty$. As $q\to q_m-$, the integral has a finite limit $\zeta_m<0$, since $\rho(q)$ is of order $(q_m-q)^{1/(\gamma-1)}$ near $q_m$. Hence $\zeta$ maps $(0,q_m)$ bijectively onto $(\zeta_m,+\infty)$. By the inverse function theorem, the function $q=q(\zeta)$ is analytic near each point of this interval. Substituting it into the formula for $K$ establishes the analyticity of $K(\zeta)$ throughout the interval $(\zeta_m,+\infty)$.
\end{remark}

\section*{Acknowledgments}
The author thanks I.~A.~Bogaevsky and A.~A.~Davydov for helpful discussions.

\end{document}